\documentclass[12pt]{article}
\usepackage[usenames]{color}
\usepackage{colortbl}
\usepackage{tikz-cd}
\usepackage{xcolor}
\usepackage[bbgreekl]{mathbbol}

\usepackage{amscd,amsmath, amssymb, fancyhdr, mathbbol,  url, euscript, amssymb}
\usepackage[backref=page]{hyperref}
\usepackage{mathtools}

\hypersetup{
	colorlinks   = true,
	citecolor    = magenta,
	linkcolor    =blue,
	urlcolor     =magenta	
}

\numberwithin{equation}{section}
\newcommand{\version}{}

\def\eqref#1{(\ref{#1})}

\newcommand{\R}{{\Bbb R}}

\def\1{\sqrt{-1}\:}

\newcommand{\cntrct}                % contraction with a vector field
{\hspace{2pt}\raisebox{1pt}{\text{$\lrcorner$}}\hspace{2pt}}

\renewcommand{\bar}{\overline}
\renewcommand{\epsilon}{\varepsilon}
\renewcommand{\geq}{\geqslant}
\renewcommand{\leq}{\leqslant}

\newcommand{\be}{\begin{equation}}
\newcommand{\bea}{\begin{eqnarray}}
\newcommand{\eea}{\end{eqnarray}} 
\newcommand{\ee}{\end{equation}}

\newcommand{\Id}{\operatorname{Id}}

\newcommand{\Aut}{\operatorname{Aut}}

\newcommand{\Lie}{\operatorname{Lie}}

\newcommand{\Tr}{\operatorname{Tr}}

\newcommand{\Ker}{\operatorname{Ker}}

\newcommand{\vp}{\varphi}

\newcommand{\ve}{\varepsilon}
\newcommand{\p}{\partial}
\renewcommand{\d}{\delta}
\newcommand{\D}{\Delta}
\newcommand{\na}{\nabla}

\newcommand{\Ric}{\text{Ric}}

\renewcommand{\Re}{\operatorname{Re}}

\renewcommand{\o}{\omega}

\newcounter{Mycounter}[section]
\newcounter{lemma}[section]
\newcounter{claim}[section]
\newcounter{sublemma}[section]
\newcounter{corollary}[section]
\newcounter{theorem}[section]
\newcounter{conjecture}[section]
\newcounter{proposition}[section]
\newcounter{definition}[section]
\newcounter{example}[section]
\newcounter{remark}[section]
\newcounter{problem}[section]
\newcounter{question}[section]
\makeatletter

\@addtoreset{equation}{section} \@addtoreset{footnote}{section}
\makeatother

\begin{document}
\title{A priori estimates for parabolic Monge-Ampere equations on Fano manifolds\\ {\small }}
\author{Nikita Klemyatin}
\date{}
\maketitle

\begin{abstract}
Consider a Fano manifold $X$ with $\o_0 \in c_1(X) - [\eta]$, where $\eta \geq 0$ is smooth. We establish a Harnack-type estimate and a new gradient estimate for the inverse Monge-Ampere flow and for the normalized twisted K\"ahler-Ricci flow. Using these estimates, we establish smooth convergence for both flows when the underlying manifold admits a twisted K\"ahler--Einstein metric. For the K\"ahler-Ricci flow starting from an invariant initial metric, our proof avoids the Perelman's estimates.
	{\footnotesize }
\end{abstract}

%\tableofcontents

\section{Introduction}

The present paper studies a priori estimates and long-time behaviour of certain parabolic Monge-Ampere type equations on Fano manifolds. These equations are equations on the K\"ahler potential for a K\"ahler metric in the class $c_1(X) - [\eta]$ with smooth semipositive form $\eta$, and they are tied to the existence of the twisted K\"ahler--Einstein metrics.
\begin{equation}
	\Ric(\o_{KE}) = \o_{KE} + \eta.
\end{equation}

It is known, that such metric does not exist on certain Fano manifolds, even if $\eta = 0$. In this case the first obstructions were found in the 1950s in \cite{Matsushima57}, and, later, in the 1980s by Futaki in \cite{Futaki83}. After decades of work, the criterion for the existence of such metric was established by X. Chen, S. Donaldson and S. Sun in \cite{CDS15a, CDS15b, CDS15c}, and, by G. Tian in \cite{Tian15}. The key to their result is the following. If we fix an arbitrary K\"ahler metric $\o_0 \in c_1(X) - [\eta]$, then the twisted K\"ahler--Einstein metric is given by the solution to the following complex Monge-Ampere equation:
\begin{equation}
	\o_\vp^n = e^{-\vp+f_0}\o_0^n.
\end{equation}  

To find such a metric, one needs to solve this equation. There are many ways to solve this Monge-Ampere equation. On the elliptic side, there are the continuity path, introduced by Aubin \cite{Aubin84, DatarSzekelyhidi16}, and the continuity path of Chen, Donaldson and Sun. One can formulate this as a variational problem, and try to minimize the functional $\mathcal{D}$, as it was done in \cite{BBEGZ19}. On the parabolic side, there is a K\"ahler-Ricci flow (KRF) approach. The K\"ahler Ricci flow is the flow of metrics, governed by the equation
\begin{equation}
	\dot{\o}_\vp = \o_\vp + \eta - \Ric(\o_\vp) , \quad \o_\vp(0) = \o_0 \in c_1(X) - [\eta]
\end{equation} 

This flow can be rewritten as a nonlinear parabolic Monge-Ampere equation
\begin{equation}
	\dot{\vp} = \log{\o_\vp^n \over \o^n} + \vp - f_0 -\beta(t), , \quad \beta(t) = -\log {1 \over V}\int_X e^{-\vp + f_0}\o^n. 
\end{equation}
The other natural parabolic flow was introduced by Collins, Hisamoto and Takahashi in \cite{CHT17}. This equation is called the inverse Monge-Ampere flow (iMA). It can be written as
\begin{equation}
	\dot{\vp} = 1 - {\o^n \over \o_\vp^n}e^{-\vp + f_0 + \beta(t)}, \quad \beta(t) = -\log {1 \over V}\int_X e^{-\vp + f_0}\o^n. 
\end{equation} 
The latter flow is quite natural from variational perspective, however, many analytic questions about it remain unanswered. Perhaps, it is worth to mention, that in the real case, the similar Monge-Ampere equation was introduced by Krylov in \cite{Krylov76}. Indeed, we can write this equation as
\begin{equation}
	(1 -\dot{\vp})\o_\vp^n = \o^ne^{-\vp + f_0 + \beta(t)}
\end{equation} 
which is the complex version of Krylov's Monge-Ampere equation.

The convergence and analytic behaviour of the K\"ahler-Ricci flow on Fano manifolds, which admit a K\"ahler--Einstein metric are well understood. Perhaps the most important breakthrough in this case is the unpublished theorem of Perelman, later proved in \cite{CS16, SesumTian,GPS22}. In summary, they showed that the K\"ahler-Ricci flow converges in $C^\infty$ to a K\"ahler--Einstein metric, if the underlying Fano manifold admits one. All proofs heavily rely on the Perelman's estimates, and no known proofs avoid them. See also \cite{JST23} for an independent proof of the Perelman's estimates.

The convergence of iMA in the presence of a K\"ahler--Einstein metric is established in \cite{CHT17}, and it is rather weak. The approach of Collins, Hisamoto and Takahashi is essentially based on ideas from \cite{BBEGZ19} and \cite{He}. They were able to show, that the flow converges in $L^p$, provided that $\Aut_0(X) = \{\Id\}$, and as currents modulo $\Aut_0(X)$ in general. However, they were unable to show the smooth convergence for the flow. The reason for that is the lack of a priori estimates, and in particular, the analogue of Perelman's estimates. These estimates, which control the Ricci potential, the diameter and guarantee the noncollapsing along the flow, are the deep result, which invokes fundamental monotonicity of Perelman's $\mathcal{W}$-functional along the Ricci flow on compact Riemannian manifolds. Such estimates for the inverse Monge-Ampere flow, in fact, do not hold on some  K-unstable manifolds, as it was shown in \cite[Section 6]{CHT17}. This indicates that in the course of proving smooth convergence of the inverse Monge-Ampere flow, one needs to develop a different approach to establish a priori estimates, which does not rely on the control of the Ricci potential.

On the other hand, one could guess that if such a route and such estimates are available for the inverse Monge-Ampere flow, then the analogous estimates should be also available for the K\"ahler-Ricci flow, giving a different way to show the convergence of the Ricci flow on K-stable Fano manifolds.

Our first result is the following theorem, which establishes the higher order estimates for both flows, provided we have the uniform $C^0$-control of the solution.

\hfill

\begin{theorem}\label{TheMainTheorem}
	Assume $\vp(t)$ is either a solution to the twisted K\"ahler-Ricci flow or the inverse Monge-Ampere flow on a Fano manifold $X$. Assume there exists a real number $A>0$, such that 
	\[||\vp(t)||_{C^0(X)} \leq A\]
	along either flow. Then there are constants $B,C_k>0$, which depend only on $A$ and the background metric, such that along either flow the following a priori estimates hold:
	\begin{align*}
		&||f_\vp||_{C^0(X)} \leq B
		\\
		&||\vp(t)||_{C^k(X)} \leq C_k.
	\end{align*}
	Moreover, both flows converge exponentially fast to a twisted K\"ahler--Einstein metric. 
\end{theorem}

\hfill

The proof of this theorem is similar for both flows. Unlike the standard approach for the K\"ahler-Ricci flow, like in \cite{TZ07,PSS07,TZ13} and \cite{GPS22}, which is based on combinations of the parabolic version of Yau's estimates from \cite{Yau78} with Perelman's estimates from \cite{SesumTian,CS16}, we need an additional ingredient in order to establish the uniform control of the Ricci potential. First of all, we establish $C^1$-estimate for both flows. Once we have the uniform bound for the gradient, we may establish the estimates on the Ricci potential: for the K\"ahler-Ricci flow the estimate follows from Yang Li's diameter bound \cite[Theorem 4.1]{YangLi21}, and for the inverse Monge-Ampere flow this follows from the maximum principle argument, similar to \cite[Section 4]{CHT17}.

This theorem states, that the uniform bound for $\vp(t)$ along either flow is enough for the convergence. However, the uniform bound for $\vp(t)$ is quite difficult itself: while it is possible in some cases to show the upper bound for $\sup_X \vp(t)$ via the Moser-Trudinger inequality, the lower bound for $\inf_X \vp(t)$ requires an additional work. The reduction to Kolodzej's estimate (\cite{PSS07, TZ07,GPS22}) is unavailable, since such argument again requires the uniform control for the Ricci potential. 

Motivated by this, we show the following a priori estimate, which holds for arbitrary underlying manifolds, not necessary those, even for those, which does not admit a (twisted) K\"ahler--Einstein metric.

\hfill

\begin{theorem}\label{MainTheorem1}
	Let $X$ be a Fano manifold, $\o_0 \in c_1(X) - [\eta]$, where $\eta \geq 0$ is a smooth form. Then for any $\ve >0$ there are $C_{1,\ve}, C_{2,\ve} >0$, which depend only on the background data, such that the following holds: if $\vp(t)$ is a solution to either K\"ahler-Ricci flow, or to the inverse Monge-Ampere flow with $\vp(0) = 0$, then
	\begin{align*}
		&-\inf_{X \times [0;T]} \vp(t) \leq  C_{1,\ve} \log \Bigg(\sup_{t \in [0;T]}{1\over V}\int_X e^{-(2+\ve)\vp(t)} \o_0^n\Bigg) +  C_{1,\ve} 
		\\
		&\leq C_{2,\ve}\big(\sup_{X \times [0;T]}\vp(t) + 1\big).
	\end{align*}
\end{theorem}

\hfill 

Again, the proof of this estimate is similar to both flows, and does not require any control for the Ricci potential. The similar, but slightly stronger pointwise Harnack estimate for the K\"ahler-Ricci flow, was established by Rubinstein in \cite{RubinsteinNadel}. However, his argument relies on the Perelman's estimate. The proof of \ref{MainTheorem1} is based on the ABP-argument, similar to \cite{PT21}, and the Moser-Trudinger inequality from \cite{GPT21}. We would like to mention, that this theorem, together with \ref{TheMainTheorem} strengthen the result of \cite[Theorem 1.1]{NK2024}, and gives results, parallel to \cite[Theorem 3.1]{ChenWang10}.

Finally, as an application of these two theorems, we establish the following result, which addresses the smooth convergence of the K\"ahler-Ricci flow and the inverse Monge-Ampere flow. 

\hfill

\begin{theorem}\label{MainTheorem2}
		Assume $X$ is Fano, and it admits a twisted K\"ahler--Einstein metric $\o_{KE}$.
		\[\Ric(\o_{KE}) = \o_{KE} + \eta, \quad \eta ~\text{is smooth, and}~ \eta \geq 0.\] 
		
		Then the following holds: 
	\begin{itemize}
		\item[A.] Starting from any metric $\o_0$, the inverse Monge-Ampere flow converges in $C^\infty$ exponentially fast to (a perhaps different) twisted K\"ahler--Einstein metric.
		
		\item[B.] Assume that the center of $\Aut_0(X,\eta)$ is finite. Let $K \subset \Aut_0(X,\eta)$ be the maximal compact subgroup,  and $\o_0 \in c_1(X) - [\eta]$ is a $K$-invariant K\"ahler metric. Without assuming the Perelman's estimates, the K\"ahler-Ricci flow, starting from $\o_0$ converges in $C^\infty$ exponentially fast to a unique $K$-invariant twisted K\"ahler--Einstein metric. The convergence holds in $C^\infty$.
	\end{itemize}
\end{theorem}

\hfill

The group $\Aut_0(X,\eta)$ in Part B of the theorem is the group of the Lie algebra of  the holomorphic vector fields, that annihilate $\eta$. As we mentioned earlier, the part A of this theorem was proved only recently in \cite{Yao26} by different methods and only in untwisted case. Part A is the full analog of \cite[Theorem 1]{CS16} for the iMA flow. The part B is known, but the Perelman's estimates are crucial in this case (see \cite{PSS07, TZ07, TZ13} and \cite{GPS22}). Our proof bypasses these estimates completely. 

%and unifies approach from \cite{BBEGZ19,BBJ21} with approach, based on the a priori estimates from \cite{PSS07, TZ07, TZ13, PS04, PSSW09}. 

The organization of the paper is as follows. In Section \ref{SectionPrelim} we recall basic facts both flows. In Section \ref{SectionC1} we prove \ref{TheMainTheorem}. In Section \ref{SectionC0} we prove \ref{MainTheorem1}, and discuss some possible generalizations. Finally, in Section \ref{SectionFinale} we prove \ref{MainTheorem2}. 

\textbf{Acknowledgements:} The author is grateful to Tristan Collins, Yingying Zhang and Shing-Tung Yau for discussions and encouragement. During the finalization work on this paper author found that the result of Part A of \ref{MainTheorem2} was proved in \cite{Yao26} by a different method. However, the results of \cite{Yao26} does not establish the rate of convergence of the flow, and the result stated in the untwisted setting.  

\textbf{AI disclosure:} The author started this project a long time ago, and most parts of \ref{TheMainTheorem} for the iMA flow had been known to him for a long time. Later, the author realized that these estimates also work for the Kähler–Ricci flow. AI pinpointed a mistake in an earlier version of \ref{infbound} and suggested a way to repair it. The author substantially modified this idea and observed that the proof applies to both flows regardless of the presence of a Kähler–Einstein metric. In addition, AI suggested a slightly more streamlined argument in the proof of inequality \ref{InequalityForNormsOfHOne}, based on the formula for Futaki invariant from \cite[Section 3.2]{RS21}. This proof was incorporated into the text. All other statements are due to the author. AI was also used as an adversarial reader and for the bibliography. The author is solely responsible for the correctness and validity of the results of this paper.

\section{Preliminaries.}\label{SectionPrelim}
\subsection{The K\"ahler-Ricci flow and the inverse Monge-Ampere flow.}
%\subsection{Basic estimates along the flow.}\label{BasicPrelim}

\hfill

Consider a Fano manifold $X$, and fix $\eta \ge 0$. Assume that $[\o_0] = c_1(X) - [\eta]$. There is a function $f_0 \in C^\infty(X)$, called \textbf{the Ricci potential}, such that
 \[\Ric(\o_0) = \o_0 + \eta + dd^cf_0, \quad \int_X e^{f_0}\o^n_0 = \int_X \o^n_0 = V.\]
 
Here $d^c = {\1 \over 2}(\bar{\p} - \p)$, so $dd^c = \1 \p \bar{\p}$.

For any other metric $\o_\vp = \o + dd^c\vp \in [\o_0]$ we have the following Monge-Ampere type relation:

\begin{equation}\label{FanoMA}
e^{f_\vp}\o^n_\vp = e^{f_0 - \vp + c(\vp)}\o^n_0,	
\end{equation}

where $f_\vp$ is the Ricci potential for $\o_\vp$, and $c(\vp)$ is a normalizing constant.

The (normalized) K\"ahler-Ricci flow is the flow, defined as follows:

\begin{equation}
	\dot{\o}_\vp = - \Ric(\o_\vp) + \o_\vp + \eta, \quad \o_\vp(0) = \o_0.
\end{equation}

One may rewrite this as a parabolic Monge-Ampere equation:

\begin{equation}\label{pMAKRF}
	\dot{\vp} = \log \frac{\o^n_\vp}{\o^n_0} + \vp - f_0 - \beta(t), \quad \vp(0) = 0.
\end{equation}

or, equivalently, in terms of the Ricci potential, as

\begin{equation}\label{pMAKRF2}
	\dot{\vp} = -f_\vp.
\end{equation}

In the same setting, the inverse Monge-Ampere flow is defined as follows:

\begin{equation}\label{iMA}
	\dot{\vp} = 1 - e^{f_\vp} = 1 - \frac{\o^n_0}{\o^n_\vp}e^{-\vp + f_0 + \beta(t)}, \quad \vp(0) = 0.
\end{equation}

Note, that on the level of potentials $\eta$ enters into the equations only via $f_0$. Also, in both cases the normalizing constant $\beta(t) =c(\vp(t))$ is defined as follows:

\[\beta(t) = - \log\Bigg({1 \over V}\int_X e^{f_0 - \vp(t)}\o^n_0\Bigg).\]

The behaviour of $\beta(t)$ along both flows is described in the following proposition.

\hfill

\begin{proposition}\label{ConvexityOfBeta}
	Along either the K\"ahler-Ricci flow, or the inverse Monge-Ampere flow, the following holds:
	\begin{align}
		&\dot{\beta}(t) \leq 0
		\\
		& \ddot{\beta}(t) \geq 0.
	\end{align}
\end{proposition}

\hfill

\begin{proof}
	This can be found in \cite{CS16} and \cite{CHT17}. For the reader's convenience, we give here a unified proof.
	Clearly, 
	\[\dot{\beta} = {1 \over V}\int_X \dot{\vp} e^{f_\vp}\o_\vp^n.\]
	Along the KRF, we have $\dot{\vp} = -f_\vp$, so the claim follows from the Jensen inequality. For the iMA flow, we have $\dot{\vp} = 1 - e^{f_\vp}$, so
	\[\dot{\beta} = -{1 \over V}\int_X(1 - e^{f_\vp})^2\o_\vp^n.\]
	Now, for the second derivative we have 
	\begin{align}
		&\ddot{\beta} = {1 \over V}\int_X \ddot{\vp} e^{f_\vp}\o_\vp^n - {1 \over V}\int_X \dot{\vp}(\dot{\vp} - \dot{\beta}) e^{f_\vp}\o_\vp^n.
	\end{align}
	
	The calculations from \cite{CS16,CHT17} allow us to show that we have
	\[\ddot{\beta} = {1 \over V}\int_X |\bar{\p}\dot{\vp}|^2e^{f_\vp}\o_\vp^n - {1 \over V}\int_X (\dot{\vp} - \dot{\beta})^2 e^{f_\vp}\o_\vp^n\]
	for the K\"ahler-Ricci flow, while for the inverse Monge-Ampere flow we have
	\[\ddot{\beta} = {2 \over V}\int_X |\bar{\p}\dot{\vp}|^2e^{f_\vp}\o_\vp^n - {2 \over V}\int_X (\dot{\vp} - \dot{\beta})^2 e^{f_\vp}\o_\vp^n.\]
	
	The nonnegativity of the right hand side follows from the H\"ormander $L^2$-estimate, if we endow $-K_X$ with the metric $H_\vp = e^{f_\vp}\o_\vp^n$. Indeed, by our assumptions, the metric is positively curved, and moreover,
	\[-\sqrt{-1}\p\bar{\p}\log H_\vp \geq \o_\vp.\]
\end{proof}

\hfill

\begin{remark}
	Our proof of \ref{ConvexityOfBeta} is similar to proof of \cite[Theorem 3.1]{Bern09}, and works for flows with singular Ricci potentials (as long as flow exist, and all the derivatives make sense). 
\end{remark}

\hfill

For the K\"ahler-Ricci flow we need the following statement, which we use later.

\hfill

\begin{proposition}\label{NoWFunctional}
	Consider the K\"ahler-Ricci flow \ref{pMAKRF}, and the quantity $\beta(t) = - \log {1 \over V}\int_X e^{f_0 - \vp(t)}\o^n_0$. If $|\vp(t)|$, is bounded, then $|\dot{\beta}(t)|$ is bounded along the flow. Moreover, $\dot{\vp}(t)$ is uniformly bounded from below.
\end{proposition}

\hfill

\begin{proof}
	First, note that $\beta(t)$ is bounded above and below. Next, it follows from equation \ref{pMAKRF}, that
	\[(\p_t - \Delta_t)\dot{\vp} = \dot{\vp} - \dot{\beta}(t).\]
	
	By \ref{ConvexityOfBeta} we have $\dot{\beta}(t) \leq 0$, and $\ddot{\beta}(t) \geq 0$. Hence $\dot{\beta}(t) \xrightarrow[t \to +\infty]{}0$, thus bounded. 
	Now argument from \cite[Lemma 5]{SesumTian} applies directly, and gives us the uniform lower bound for $\dot{\vp}$.   
\end{proof}

\hfill

\subsection{The Futaki invariant for twisted K\"ahler--Einstein metrics.}

Now we give a brief overview of the Futaki invariant for the twisted K\"ahler--Einstein setting. It was introduced by Stoppa \cite{Sto09}. We here follow the explanation from Ross and Szekelyhidi \cite[Section 3.2]{RS21}.

Let $(X,\o)$ be a Fano manifold with $\o \in c_1(X) - [\eta]$. We denote the algebra of holomorphic vector fields of $X$ by $\Lie \Aut_0(X)$. Consider the following Lie subalgebra of $\Lie \Aut_0(X)$:
\begin{equation}\label{DefinitionOfLieAlgOfAut}
	\Lie \Aut_0(X,\eta) = \{ \xi \in \Lie \Aut_0(X) ~|~ \iota_\xi \eta = 0\}.
\end{equation} 

Every $\xi \in \Lie \Aut_0(X,\eta)$ has a unique potential (Hamiltonian) $h_\xi$, which has average zero with respect to $\o$. We denote the space of such Hamiltonians by $\text{Ham}(X,\o, \eta)$.

\hfill

\begin{definition}\label{DefinitionFutakiInvariant}
	We define the \textbf{twisted Futaki invariant} as
	\[\text{Fut}_\eta(\xi) = {1 \over V}\int_X \xi(f)\o^n = -{1 \over V}\int_Xh_\xi(R-n -\Tr_\o\eta)\o^n.\]
	
	Here $f$ stands, as usual, for the Ricci potential of $\o$.
\end{definition}

\hfill

The following theorem is well known.

\hfill

\begin{theorem}\label{FutakiProperties}
	The twisted Futaki invariant does not depend on the choice of $\o \in c_1(X)-[\eta]$. If $X$ admits a twisted K\"ahler--Einstein metric, then $\text{Fut}_\eta \equiv 0$. Also, $\text{Fut}_\eta$ vanishes on commutators.
\end{theorem}

\hfill

Now consider the operator $L_f=- \na^{\bar k}\na_{\bar k} - \na^{\bar k}f\na_{\bar k} = \bar{\p}_f^*\bar{\p}$. Then for any $h_\xi \in \text{Ham}(X,\o,\eta)$ we have
\begin{equation}\label{PotentialHoloIsAnEigenfunction}
	L_f h_\xi = h_\xi - {1 \over V}\int_X h_\xi e^f\o^n.
\end{equation}
On the other hand, any eigenfunction of $L_f$ with an eigenvalue $1$ is a potential for a holomorphic vector field. We denote this eigenspace by $\Lambda_1(L_f)$. 

Note that if we integrate \ref{PotentialHoloIsAnEigenfunction} against $\o^n/V$, we obtain
\begin{equation}\label{AnotherDefinitionOfFutaki}
	\text{Fut}_\eta(\xi) = {1 \over V}\int_X h_\xi(e^f-1)\o^n.
\end{equation}

This is a form of Futaki invariant from \cite[Section~3.2]{RS21}.

\subsection{Functionals and their monotonicity properties.}

We want to introduce some functionals on the space 
\[\mathcal{H} = \{\vp \in C^\infty(X) ~|~ \o_\vp = \o_0 + i \p \bar{\p} \vp >0\}.\] 

If $K$ is the compact subgroup of $\Aut_0(X)$, then we denote by $\mathcal{H}^K$ the space of $K$-invariant functions of $\mathcal{H}$.

First of all, we introduce $I$ and $J$ functionals of Aubin on $\mathcal{H}$:
\begin{align}
	&J(\vp) = {1 \over V} \sum_{j=0}^{n-1}{n-j \over n+1}\int_X \1 \p \vp \wedge \bar{\p} \vp \wedge \o^{n-j-1}_0 \wedge \o^j_\vp,
	\\
	&I(\vp) = {1 \over V}\int_X \vp (\o^n_0 - \o^n_\vp), \quad \vp \in \mathcal{H}.
\end{align}

We have the following inequality:
\[{1 \over n}J(\vp) \leq (I-J)(\vp) \leq nJ(\vp).\]

We also define the functional $E$:

\[E(\vp) = {1 \over V}\int_X \vp \o^n_0 - J(\vp).\]

This functional is primitive to MA operator in the following sense:
\[\d E(\vp) = {1 \over V}\int_X \d \vp \o^n_\vp.\]

Finally, we introduce the Mabuchi functional $\mathcal{M}$ and the Ding functional $\mathcal{D}$ as follows:
\begin{align}\label{MabuchiAndDing}
	&\mathcal{M}(\vp) = {1 \over V}\int_X \log \frac{\o^n_\vp}{\o^n_0}\o^n_\vp - {1 \over V}\int_X f_0\o^n_\vp - (I-J)(\vp),
	\\
	&\mathcal{D}(\vp) = -E(\vp) -\log\Bigg({1 \over V}\int_X e^{f_0 - \vp}\o^n_0\Bigg).
\end{align}

Their variations are given by the following:
\begin{align}
	&\d\mathcal{M}(\vp) = -{1 \over V}\int_X \d \vp\Delta_\vp f_\vp\o_\vp^n=-{1 \over V}\int_X \d \vp(R_\vp -n - \Tr_{\o_\vp}\eta)\o_\vp^n,
	\\
	&\d\mathcal{D}(\vp) = {1 \over V}\int_X \d\vp(e^{f_\vp} - 1)\o_\vp^n.
\end{align}

The inverse Monge-Ampere flow \ref{iMA} is the gradient flow for $\mathcal{D}$. Moreover, we have the following proposition, which summarizes the properties of these functionals:

\hfill

\begin{proposition}\label{MonotonicityOfDingAndMabuchi}
	\begin{enumerate}
		\item Both $\mathcal{M}$ and $\mathcal{D}$ are decreasing along \ref{pMAKRF} and \ref{iMA}.
		
		\item The functional  $\mathcal{D}$ is convex along the inverse Monge-Ampere flow.
		
		\item The functional $E(\vp)$ is constant along the inverse Monge-Ampere flow. In particular, if we assume that $\vp(0) = 0$, then $E(\vp(t)) \equiv 0$ along the inverse Monge-Ampere flow.
	\end{enumerate}
\end{proposition}

\hfill

This statement follows from the variational formulae above. 

Finally, we recall the following definition.

\hfill

\begin{definition}\label{Coercivity}
	Let $\mathcal{F}$ be either the Mabuchi functional $\mathcal{M}$, or the Ding functional $\mathcal{D}$. Let $\mathcal{A}$ be a subset of $\mathcal{H}$. The functional $\mathcal{F}$ is {\it coercive} on $\mathcal{A}$, if there exist $A,B>0$ such that for any $\vp \in \mathcal{A}$  we have
	\[\mathcal{F}(\vp) \geq AJ(\vp) - B.\]
\end{definition}

\hfill

It is well-known that $\mathcal{M}$ is coercive if and only if $\mathcal{D}$ is coercive. Moreover, we have the following theorem.

\hfill

\begin{theorem}\label{PSSWDR}
	Assume $X$ is Fano, $\o_0 \in c_1(X) - [\eta]$ is a $K$-invariant K\"ahler metric, and  $\eta \geq 0$ is smooth. 
	\begin{itemize}
		\item[A.] 
		 Assume $\eta = 0$, and let $K$ be the maximal compact subgroup of $\Aut_0(X)$. Then the following are equivalent:
		\begin{enumerate}
			\item There exists a unique K\"ahler--Einstein metric $\o_{KE} = \o_0 + dd^c \vp_{KE}$ with $\vp_{KE} \in \mathcal{H}^K$ and the center of $\Aut_0(X)$ is finite;
			
			\item The functionals $\mathcal{D}$ and $\mathcal{M}$ are coercive on $\mathcal{H}^K$. 
		\end{enumerate}
		
		\item[B.] 
			Assume $\eta \neq 0$ is smooth. Let $\Aut_0(X,\eta)$ be the subgroup of $\Aut_0(X)$ with the Lie algebra $\Lie \Aut_0(X,\eta)$ (which we defined in \ref{DefinitionOfLieAlgOfAut}), and let $K$ be the maximal compact subgroup of $\Aut_0(X,\eta)$. If there is a unique $K$-invariant twisted K\"ahler--Einstein metric, then both $\mathcal{D}$ and $\mathcal{M}$ are coercive on $\mathcal{H}^K$.  
		
	\end{itemize}
\end{theorem}

\hfill

For the proof of Part A of this theorem is proved in \cite{DR17,PSSW08}, and the proof of Part B is due to \cite[Theorem 2.19]{BBJ21}. Indeed, one just need to observe that a geodesic with endpoints in $\mathcal{H}^K$ should be $K$-invariant, because of the uniqueness of solution to the Dirichlet problem to a degenerate Monge-Ampere equation, see \cite[Theorem 14]{PSS-MA-Survey}. Now the argument of \cite[Lemma 2.15 and Lemma 2.18]{BBJ21} can be carried over verbatim.

Finally, we define \textbf{the Ricci-Calabi energy} as

\begin{equation}\label{RicciCalabiDefinition}
	R(\vp) = {1 \over V}\int_X (e^{f_\vp} -1)^2\o_\vp^n.
\end{equation}

\hfill

It is clear that $R(\vp) = 0$ if and only if $\vp$ defines a twisted K\"ahler--Einstein metric. Also, along the inverse Monge-Ampere flow we have the following identity:

\begin{equation}\label{DingAndCalabi}
	\dot{\mathcal{D}} = \dot{\beta} = -R(\vp).
\end{equation}

This identity is important for the proof of \ref{TheMainTheorem}. 

\section{The gradient estimate for $\vp(t)$, and proof of \ref{TheMainTheorem}.}\label{SectionC1}

In this section we prove \ref{TheMainTheorem}. We do this by the parabolic version of gradient estimate for $\vp$ due to Blocki and Phong-Sturm (see \cite{B09a, PS09c}). Before we proceed, we need to fix some notation.

Let $\vp = \vp(t)$ be a solution to either \ref{pMAKRF} or \ref{iMA}. The initial metric $\o_0$ has the components $\hat{g}_{j \bar k}$, and $\o_\vp$ has the components $g_{j \bar k} = \hat{g}_{j \bar k} + \vp_{j \bar k}$. The covariant derivatives, Laplacians, curvatures, etc. with respect to $\o_0$ and $\o_\vp$ are denoted by $\hat{\na}, \hat{\D}, \hat{R}_{c \bar d ~ b}^{~~ a}$ and $\na, \D, R_{c \bar d ~ b}^{~~ a}$ respectively. 

We also use the following notation:
\begin{align*}
	&|\na\vp |^2_{\hat{g}} = \hat{g}^{j \bar k}\vp_j \vp_{\bar k}, ~|\na\vp |^2_{g} = g^{j \bar k}\vp_j \vp_{\bar k}
	\\
	&|\bar{\na} \na \vp|^2_{\hat{g} g} = \hat{g}^{j \bar k}g^{l \bar m}\vp_{j \bar m} \vp_{l \bar k}.
	%\\
	%& S = \langle \hat{\na}\hat{\na} \vp , \na \vp \rangle_{\hat{g}}, ~T = \langle \bar{\na} \na \vp, \na \vp \rangle_{\hat{g}}
\end{align*}

\hfill

\begin{proposition}\label{GradientEstimateForPhi}
	Let $X$ be as in \ref{TheMainTheorem}. Assume that there is a  constant $C_0>0$, such that $||\vp||_{C^0(X)}\leq C_0$ along either the K\"ahler-Ricci flow \ref{pMAKRF}, or the inverse MA flow \ref{iMA}. Then there is a uniform constant $C = C(X, \o_0, C_0)>0$
	\[|\na \vp|^2_{\hat{g}} \leq C\]
	along the flow.
\end{proposition}

\hfill

Before we proceed, we need a corollary of the inequality \cite[(5.11)]{PSS-MA-Survey}:

\hfill

\begin{lemma}\label{LaplaceInequalityForGrad}
	Let $(X,\o_0)$ be a Fano manifold, $\o_0 \in c_1(X)-[\eta]$. Let $\o_\vp$ be another metric with bounded $\vp$, and $\gamma: \R \to \R$ is a smooth function. Then at the maximum point of $\log|\na \vp|^2_{\hat{g}} - \gamma(\vp)$ we have
	\begin{align*}
		&\Delta (\log|\na \vp|^2_{\hat{g}} - \gamma(\vp)) \geq -2\Re \frac{\hat{g}^{j \bar k}\na_j f_\vp \na_{\bar k}\vp}{|\na \vp|^2_{\hat{g}}} - 2 - \frac{2C_1}{|\na \vp|_{\hat{g}}} - \Lambda \Tr_{\o_\vp}\o_0
		\\
		&+ 2 \gamma'(\vp)\frac{|\na \vp|^2_{g}}{|\na \vp|^2_{\hat{g}}} - 2\gamma'(\vp) - \gamma'(\vp)\Delta \vp -\gamma''(\vp)|\na \vp|^2_{g},
	\end{align*} 
	and $C_1, \Lambda >0$ depend only on $(X, \o_0)$
\end{lemma}

\hfill

\begin{proof}
	We recall the argument from \cite[(5.11)]{PSS-MA-Survey}. We start with the standard computation:
	\[\Delta|\na \vp|^2_{\hat{g}} = |\hat{\na} \hat{\bar \na} \vp|_{g\hat{g}}^2 + |\hat{\na} \hat{ \na} \vp|_{g\hat{g}}^2 + g^{j \bar k}\hat{g}^{a \bar b}\hat{ \na}_j\hat{ \na}_{\bar k}\na_a \vp\na_{\bar b}\vp + g^{j \bar k}\hat{g}^{a \bar b}\na_a \vp\hat{\na}_j\hat{\na}_{\bar k}\na_{\bar b}\vp.\]
	Now assume that 
	\[\o_\vp^n = e^F\o_0^n.\]
	Then, by commuting covariant derivatives, we obtain
	\begin{align*}
		&g^{j \bar k}\hat{\na}_j\hat{\na}_{\bar k}\na_a \vp = g^{j \bar k}\hat{\na}_a\hat{ \na}_{\bar k}\na_j \vp = g^{j \bar k}\hat{ \na}_a g_{j \bar k} = \hat{\na}_a \log \o_\vp^n = \na_a F
		\\
		&g^{j \bar k}\hat{\na}_j\hat{\na}_{\bar k}\na_{\bar b}\vp = g^{j \bar k}\hat{\na}_{\bar b}\hat{\na}_j\na_{\bar k}\vp + g^{j \bar k}\hat{R}_{j \bar b ~ \bar k}^{~~\bar s}\na_{\bar s}\vp=\hat{\na}_{\bar b} F + g^{j \bar k}\hat{R}_{j \bar b ~ \bar k}^{~~\bar s}\na_{\bar s}\vp.
	\end{align*}
	Since $X$ is Fano, and $\o_0,\o_\vp \in c_1(X) - [\eta]$, the equality \ref{FanoMA} holds. In other words, we have
	\[F = -f_\vp - \vp + f_0 +c(\vp).\] 
	Hence, plugging our $F$ in the identities above, we obtain the following inequality
	\begin{align*}
		&\Delta\log|\na \vp|^2_{\hat{g}} = {\Delta|\na \vp|^2_{\hat{g}} \over |\na \vp|^2_{\hat{g}}} -  \frac{|\na|\na \vp|^2_{\hat{g}}|^2_{g}}{|\na \vp|^4_{\hat{g}}}\geq -2\Re \frac{\hat{g}^{j \bar k}\na_j f_\vp \na_{\bar k}\vp}{|\na \vp|^2_{\hat{g}}} - 2 - \frac{2C_1}{|\na \vp|_{\hat{g}}} 
		\\
		&- \Lambda \Tr_{\o_\vp}\o_0  + \frac{|\na \bar{\na}\vp|^2_{\hat{g}g} + |\hat{\na}\hat{\na}\vp|^2_{\hat{g}g}}{|\na \vp|^2_{\hat{g}}} - \frac{|\na|\na \vp|^2_{\hat{g}}|^2_{g}}{|\na \vp|^4_{\hat{g}}}.
	\end{align*}
	
	Here $C_1$ depends only on the norm $|\na f_0|_{\hat{g}}$, and $\Lambda$ depends only on the curvature of $\hat{g}$.
	Now, the identity \cite[(5.20)]{PSS-MA-Survey} says that
	\[\frac{|\na \bar{\na}\vp|^2_{\hat{g}g} + |\hat{\na}\hat{\na}\vp|^2_{\hat{g}g}}{|\na \vp|^2_{\hat{g}}} - \frac{|\na|\na \vp|^2_{\hat{g}}|^2_{g}}{|\na \vp|^4_{\hat{g}}} 
	\geq 
	2 \gamma'(\vp)\frac{|\na \vp|^2_{g}}{|\na \vp|^2_{\hat{g}}} - 2\gamma'(\vp).\]
	Combining these two identities together with $\Delta \gamma(\vp)$ we obtain the result.	 
\end{proof}

\hfill

	Next, we consider the following function:

\[\gamma(\vp) := A\vp - {1 \over \vp  + B}\]
for some $A>0$ to be determined later, and $B$ is a constant, such that $\vp + B \geq 1$.

Note that

\begin{align}\label{GammaFacts_GradPhi}
	&\gamma'(\vp) = A + {1\over (\vp  + B)^2} \\
	& A \leq \gamma'(\vp) \leq A+1 \\
	& \gamma''(\vp) = -{2 \over (\vp  + B)^3} <0.
\end{align}

Following \cite{PS09c} and \cite[Theorem 7]{PSS-MA-Survey}, and making use of \ref{LaplaceInequalityForGrad}, we obtain the following inequality at the maximum point of the function $Q := \log |\na \vp|^2_{\hat{g}}- \gamma(\vp)$:

\begin{align}\label{ExtremaForGrad}
	&\D Q \geq  -{2\Re\hat{g}^{m \bar k}\na_mf_\vp \na_{\bar k}\vp \over |\na \vp|^2_{\hat{g}}} -2 - {2C_1 \over |\na \vp|_{\hat{g}}}- \Lambda \Tr_{\o_\vp}\o_0 
	\\
	&+ 2\gamma'(\vp){|\na \vp|^2_g \over |\na \vp|^2_{\hat{g}}} - 2\gamma'(\vp) -\gamma'(\vp)n + \gamma'(\vp)\Tr_{\o_\vp}\o_0 +{2|\na \vp|^2_g \over (\vp  +B)^3}.
\end{align}

Note that we haven't used the fact that $\vp$ is a solution of \ref{pMAKRF} or \ref{iMA}. Only \ref{FanoMA} has been used so far. 

With this in hand, we may proceed and prove \ref{GradientEstimateForPhi}. 

\hfill

\begin{proof}\textbf{of \ref{GradientEstimateForPhi}}
	
	We compute $\p_t Q$ along the flow:
	\begin{align*}
		&\p_t (\log |\na \vp|^2_{\hat{g}} - \gamma(\vp)) = \frac{2 \Re \na \dot{\vp}\cdot\bar{\na}\vp}{|\na \vp|^2_{\hat{g}}} - \gamma'(\vp)\dot{\vp}
	\end{align*}
	
	Now we split the proof into two parts: the KRF case and the inverse Monge-Ampere flow case.
	
	\hfill
	
	\textbf{The case of K\"ahler-Ricci Flow:}
	
	Assume $(x_0, t_0)$ is the point of maximum for $Q=\log |\na \vp|^2_{\hat{g}} - \gamma(\vp)$. We have $\dot{\vp} = -f_\vp$, and
	\begin{align*}
	&0 \leq (\p_t - \Delta)Q \leq -\gamma'(\vp)\dot{\vp} + 2 +{2C_1 \over |\na \vp|_{\hat{g}}}+ \Lambda \Tr_{\o_\vp}\o_0 
	\\
	&- 2\gamma'(\vp){|\na \vp|^2_g \over |\na \vp|^2_{\hat{g}}} + 2\gamma'(\vp) +\gamma'(\vp)n - \gamma'(\vp)\Tr_{\o_\vp}\o_0 -{2|\na \vp|^2_g \over (\vp  +B)^3} + C.		
	\end{align*}
	
	Let $h = \o^{-1}_0 \o_\vp$. 
	\begin{align*}
		&0 \leq (\p_t - \Delta)Q \leq - \gamma' \dot{\vp} + (\Lambda - \gamma'(\vp))\Tr h^{-1} +{2C_1 \over |\na \vp|_{\hat{g}}} -{2|\na \vp|^2_g \over (\vp  +B)^3} + C.
	\end{align*}
	We pick $A=\Lambda + 1$, and assume that $|\na \vp|^2_{\hat{g}}(x_0,t_0)>1$. Then at $(x_0,t_0)$ we have	
	\begin{align}\label{KeyIneqKRF}
		\Tr h^{-1} + {2|\na \vp|^2_g \over (\vp  +B)^3}  + \gamma' \dot{\vp}\leq C .
	\end{align}
	Clearly, this inequality, together with \ref{NoWFunctional} gives 
	\[\Tr h^{-1} \leq C, \qquad C^{-1} \leq \det h \leq C,\]
	so the eigenvalues of $h$ are bounded at $(x_0,t_0)$.
	Also, $|\na \vp|^2_g(x_0,t_0)$ is bounded as well. Now
	\[|\na \vp|_{\hat{g}}^2(x_0,t_0) \leq \Tr h(x_0,t_0) |\na \vp|_{g}^2(x_0,t_0)  \leq C.\]
	Together with uniform bound on $\vp$, this implies the uniform bound for $|\na \vp|_{\hat{g}}^2$.
	 
	\hfill
	
	\textbf{The case of inverse Monge-Ampere flow:}	
	
	We compute
	\[\p_t (\log |\na \vp|^2_{\hat{g}} - \gamma(\vp)) = -2\Re {\hat{g}^{j \bar k}\na_j e^{f_\vp}\na_{\bar k}\vp \over |\na \vp|^2_{\hat{g}} } -\gamma'(\vp)(1 - e^{f_\vp}).\]
	
	Again, at the maximum point $(x_0,t_0)$:
	\begin{align*}
		&0 \leq (\p_t - e^{f_\vp}\Delta) Q \leq (A+4)e^{f_\vp} + {2C_1e^{f_\vp} \over |\na \vp|_{\hat{g}}} + (\Lambda - \gamma'(\vp))e^{f_\vp} \Tr h^{-1} 
		\\
		&+(n+2)e^{f_\vp}\gamma'(\vp)-{2|\na \vp|^2_g e^{f_\vp} \over (\vp  +B)^3} - \gamma'(\vp).
	\end{align*}
	
	Here again $h = \o^{-1}_0\o_\vp$. We pick $A= \Lambda+1$, and assume that $|\na \vp|^2_{\hat{g}}(x_0,t_0)>1$.  We arrive at the following inequality at the point $(x_0,t_0)$:
	
	\begin{align*}
		\Tr_{\o_\vp}\o_0 + {2|\na \vp|^2_g \over (\vp  + B)^3} + {\gamma' \over e^{f_\vp}} \leq A + 4 + 2C_1 +(n+2)(A+1) = C_2.
	\end{align*}
	
	Thus,  at $(x_0,t_0)$ the eigenvalues of $\o_\vp$ again are bounded below. Also, the bound $e^{-f_\vp} \leq C$ implies that $\det h \leq C$. Hence, all eigenvalues of $h$ are bounded at $(x_0,t_0)$. The same argument as in the previous case, gives the uniform bound for $|\na \vp|_{\hat{g}}^2$ along the inverse Monge-Ampere flow.	
\end{proof}

\hfill

We have the immediate corollary.

\hfill

\begin{corollary}\label{PerelmanCorollary}
	Assume $|\vp(t)|$ is uniformly bounded along the K\"ahler-Ricci flow. Then the Perelman's estimates hold as well. 
\end{corollary}

\hfill

\begin{proof}
	By \ref{GradientEstimateForPhi} we know that the solution to the K\"ahler-Ricci flow $\vp(t)$ belongs to $C^\alpha(X, \o_0)$ for any $\alpha \in (0;1)$. Now, \cite[Theorem 4.1]{YangLi21} implies the uniform bound on the diameter of $(X, \o_\vp)$. By the estimates from \cite{SesumTian, CS16, BEG13} (the existence of $C_1$ follows from \ref{NoWFunctional}), we know that along the KRF the following holds (note that in \cite{SesumTian, CS16} the sign convention for the Ricci potential is different):
	\begin{align}\label{LiYauPerelman}
		& - C(1 + d^2_{\o_\vp}(x,x_0)) \leq f_\vp(x) \leq C_1
		\\
		&|\na f_\vp|_{\o_\vp}^2 \leq C(C_1 - f_\vp)
		\\
		&|\Delta_{\o_\vp}f_\vp| \leq C(C_1 - f_\vp).
	\end{align} 
	This, in turn, implies the bounds for $f_\vp$, its gradient and the Laplacian along the flow.
\end{proof}

\hfill

Now we turn our attention to the inverse Monge-Ampere flow. In this case, the evolution equation for the Ricci potential is non-linear, which makes the PDE part of Perelman's estimates unavailable at this point. However, the gradient estimate \ref{GradientEstimateForPhi} helps us to circumvent this difficulty.

\hfill

\begin{proposition}\label{LowerBoundForVolAlongIMA}
	If $\vp(t)$ is a bounded solution to the inverse Monge-Ampere flow \ref{iMA}, then there is a uniform constant $C>0$ such that $-C \leq f_\vp \leq C$ along the flow. In particular, the ratio ${\o^n_\vp \over \o^n_0}$ is uniformly bounded along the flow.
\end{proposition}

\hfill

\begin{proof}
	The argument here is essentially from \cite[Proposition 4.4]{CHT17}. 
	
	Consider the function $H = f_\vp - \varepsilon (\vp - \beta(t))$, where $\epsilon$ will be determined later. Then
	\[(\p_t - e^{f_\vp}\Delta)H = e^{f_\vp}|\na f_\vp|^2_{\o_\vp} + (1 + \varepsilon)(e^{f_\vp} - 1 + \dot{\beta}(t)) + \varepsilon e^{f_\vp}(n - \Tr_{\o_\vp}\o_0).\]
	At the maximum point $(x_0, t_0)$ we have $\na f_\vp (x_0, t_0) = \epsilon \na \vp(x_0,t_0)$. Also, we have 
	\[|\na \vp|^2_{\o_\vp} \leq  \Tr_{\o_\vp} \o_0 |\na \vp|^2_{\o_0} \leq C \Tr_{\o_\vp}\o_0\]
	by \ref{GradientEstimateForPhi}. 
	Hence, at $(x_0,t_0)$ we have
	\[0 \leq (\p_t - e^{f_\vp}\Delta)H \leq e^{f_\vp}(\varepsilon^2 C_1 -\varepsilon) \Tr_{\o_\vp}\o_0 + C_2e^{f_\vp}. \]
	If we pick $\varepsilon = {1 \over 2C_1}$, then at $(x_0,t_0)$ we have
	\[\Tr_{\o_\vp}\o_0 \leq C_3\]
	for some uniform constant $C_3 >0$. Hence,
	\[H(x_0,t_0) +(1+\varepsilon)(\vp(x_0,t_0) - \beta(t_0)) -f_0(x_0) = \log {\o^n_0 \over \o^n_\vp}(x_0,t_0) \leq C_4.\]
	
	On the other hand, we have
	\[H(x,t) \leq H(x_0,t_0),\]
	hence, by boundedness of $\vp$, we have $f_\vp(x,t) \leq C_5$ for some uniform constant $C_5$.
	
	For the lower bound of the Ricci potential we consider the function $G = f_\vp + 2(\vp - \beta)$. Similar calculations at the minimum point of $G$ yield:
	\[0 \geq (\p_t - e^{f_\vp}\Delta)G \geq - (e^{f_\vp} - 1 + \dot{\beta}) -2e^{f_\vp}n. \]
	Hence 
	\[e^{f_\vp} \geq {1 - \dot{\beta} \over 2n+1}.\]
	This implies that $f_\vp \geq - C$ uniformly along the flow. Now \ref{FanoMA} implies that ${\o_\vp^n \over \o_0^n}$ is uniformly bounded above and below along the flow.
	\end{proof}

\hfill 

Finally, we can give the proof of \ref{TheMainTheorem}.

\hfill

\textbf{Proof of \ref{TheMainTheorem}: }

Our assumption on $\vp$, together with \ref{PerelmanCorollary}, \ref{LowerBoundForVolAlongIMA}, and with parabolic Aubin-Yau identity (\cite[$C^2$-estimates in Lemma 2.4]{PSS07} for the KRF, and \cite[Proposition 2.6]{CHT17} for the iMA flow) imply, that there are constants $C_0,C_1,C_2>0$, such that:
\[\Tr_{\o_0} \o_\vp \leq C_0\exp (-\inf_{X\times [0;T]} f_\vp -\inf_{X\times [0;T]} \vp + C_1(\vp - \inf_{X \times [0;T]}\vp)) \leq C_2.\] 
This implies the uniform equivalence of the metrics: there exists $C>1$, such that
\[C^{-1}\o_0 \leq \o_\vp \leq C\o_0\]
along the flow. Now the higher order estimates from \cite{PSS07} or the argument of \cite[Proposition 2.7]{CHT17} give us the higher order estimates for both flows. 

The higher order estimates imply the following facts:

\begin{enumerate}
	\item The Mabuchi functional is uniformly bounded along both flows.
	
	\item There is sequence of times $t_j \to + \infty$, such that the sequence $\{\vp(t_j)\}$ converges to $\vp_\infty$, and $\vp_\infty$ defines a (twisted) K\"ahler--Einstein metric.
	
	\item The twisted Futaki invariant $\text{Fut}_\eta$ is zero (\cite{PS04}). 
	
	\item The first positive eigenvalue $\lambda$ of $\bar{\na}^*\bar{\na}$ on $(1,0)$ vector fields is bounded from below along both flows (see \cite{PS04}):
	\[\lambda(\bar{\na}^*\bar{\na}) \geq \ve >0.\]
	
	\item The smallest eigenvalue which is strictly greater than one of the drift Laplacian $L_{f_\vp} = \bar{\p}^*_{f_\vp}\bar{\p}$ on functions is bounded below along the inverse Monge-Ampere flow:
	\[\mu(L_{f_\vp}) \geq 1+\ve >1.\]
\end{enumerate}

\hfill

Perhaps the only statements, that need to be explained are (2) and (5) for the inverse Monge-Ampere flow. For (2), the convergence follows from Arzela-Ascoli, and the limit is K\"ahler--Einstein, because 
\[R(\vp_j) = {1 \over V}\int_X (e^{f_j} - 1)^2 \o_j^n \xrightarrow[j \to +\infty]{}0,\]
along the iMA flow. This implies that the Ricci potential of the limiting metric is zero.

For the eigenvalue statement in (5) we briefly explain the proof, following the idea of \cite[Theorem 4]{PS04}. Consider the operator 
\[\square_t = L_{f_\vp} -1\]
along the inverse Monge-Ampere flow. We slightly change notation, and denote by $\mu_t$ the smallest eigenvalue of $\square_t$, which is bigger than $0$.
The kernel of $\square_t$ is the eigenspace $\Lambda_1(L_{f_\vp})$ of $L_{f_\vp}$ with an eigenvalue 1, and it is isomorphic to $\Lie \Aut_0(X,\eta)$, which is the space of holomorphic vector fields, annihilating $\eta$. Thus, $\dim \Ker \square_t$ is constant along the flow. 

Consider the Sobolev spaces $L^2_k(X) = L^2_k(X,d \mu)$, where $d \mu = {e^{f_\vp}\o_\vp^n \over V}$. Since the metrics are equivalent, these norms are equivalent along the flow. Assume that there is a sequence $\o_j = \o_{\vp_j}$, which converges in $C^\infty$ to some smooth limit metric $\o_\infty$, and such that $\mu_j \to 0$. Consider 
\[\square_j \psi_j = \mu_j \psi_j, \quad ||\psi_j||_{L^2(X,d\mu_j)} = 1.\]
Then our assumption on $\mu_j$ implies that $||\psi_j||_{L^2_{2k}}$ is bounded by a constant, which depends on $k$ due to the elliptic estimates, thus, up top passing to a subsequence,  $\psi_j$ converge in $L^2$.

Clearly, an orthonormal basis of $\Ker \square_j$ converges in $L^2(X,d\mu_\infty)$ to an orthonormal basis of $\Ker \square_\infty$. Hence, for any $\rho \in \Ker \square_\infty$ we have
\[\lim_{j \to +\infty} \langle \psi_j, \rho \rangle_{L^2} \to 0.\]
On the other hand, 
\[\mu_j ||\psi_j||_j^2 = \langle \square_j \psi_j, \psi_j \rangle_j = \langle \square_\infty \psi_j, \psi_j \rangle_j + o(1)\geq \mu_\infty C||\psi_j||_\infty^2 + o(1),\]
where the scalar product is taken in $L^2(X,d\mu_j)$, and $o(1)$ tends to zero as $j \to + \infty$. Clearly, this is possible only if $\mu_\infty$ is zero. However, since $\o_\infty$ is smooth (in fact, it is K\"ahler--Einstein), the eigenvalue $\mu_\infty$ is strictly positive.

\hfill

\textbf{Proof for the K\"ahler-Ricci flow:}

For the K\"ahler-Ricci flow, we have the uniform $C^\infty$ bounds for the metrics, hence we have the uniform control of the curvature, its derivatives and the first eigenvalue of the operator $\bar{\na}^*\bar{\na}$ along the flow. Now, the arguments from \cite{PS04, PSSW09} (note that we established bounds for the Ricci potential in \ref{PerelmanCorollary}) imply the exponential convergence of the twisted K\"ahler-Ricci flow. 

\hfill

\textbf{Proof for the inverse Monge-Ampere flow:}

For the inverse Monge-Ampere flow our estimates we use the bound for $\mu(L_{f_\vp})$.

Recall that the eigenspace $\Lambda_1(L_{f_\vp})$ of $L_{f_\vp}$ with eigenvalue $1$ consists of the potentials for the holomorphic vector fields from $\Lie \Aut_0(X,\eta)$. 
Now, let 
\[h = e^{f_\vp} - 1 + \dot{\beta} = h_1 + h_\perp, \quad h_1 \in \Lambda_1(L_{f_\vp}),~h_\perp \perp \Lambda_1(L_{f_\vp}) ~\text{in}~ L^2(X,d\mu)\] 
Let 
\[\underline{h_1} = {1 \over V}\int_X h_1 \o_\vp^n, \quad \underline{h_\perp} = {1 \over V}\int_X h_\perp\o_\vp^n, \quad \dot{\beta} = \underline{h_1} + \underline{h_\perp}.\]

Then, since the Futaki invariant is zero, and by formula \ref{AnotherDefinitionOfFutaki}, we have
\begin{align*}
	&0 = \text{Fut}_\eta(\xi) = \int_X (h_1 - \underline{h_1})(e^{f_\vp}-1)\o_\vp^n= \int_X (h-\dot{\beta})\bar{(h_1 - \underline{h_1})}\o_\vp^n =
	\\
	&= ||h_1 - \underline{h_1}||^2_{L^2(X,\o_\vp^n)} + \int_X (h_\perp -\underline{h_\perp})\bar{(h_1 - \underline{h_1})}\o_\vp^n.
\end{align*}

Hence, the Cauchy inequality implies, that
\[||h_1 - \underline{h_1}||^2_{L^2(X,\o_\vp^n)} \leq ||h_\perp - \underline{h_\perp}||^2_{L^2(X,\o_\vp^n)},\]
and, by our estimates for  the Ricci potential, there is a constant $C>0$ such that
\begin{equation}\label{InequalityForNormsOfHOne}
	||h_1 - \underline{h_1}||^2_{L^2(X,d\mu)} \leq C||h_\perp - \underline{h_\perp}||^2_{L^2(X,d\mu)}
\end{equation}
where $d\mu = e^{f_\vp}\o_\vp^n$.

Note also that we have the following inequality:
\begin{equation}\label{IneqalityForRicciCalabi}
	{||e^{f_\vp} - 1||^2_{L^2(X,d\mu)} \over 2}={||h-\dot{\beta}||^2_{L^2(X,d\mu)}\over 2} \leq ||h_1 - \underline{h_1}||^2_{L^2(X,d\mu)} + ||h_\perp - \underline{h_\perp}||^2_{L^2(X,d\mu)}
\end{equation}

Then, inequalities \ref{InequalityForNormsOfHOne} and \ref{IneqalityForRicciCalabi} imply that the following inequality holds for the Ricci-Calabi energy along the flow:
\begin{equation}\label{EstimateForRCEnergy}
	R(\vp) = -\dot{\beta} = {1 \over V}\int_X (e^{f_\vp}-1)^2 \o_\vp^n \leq C||h_\perp - \underline{h_\perp}||^2_{L^2(X,d\mu)} \leq C||h_\perp||^2_{L^2(X,d\mu)}.
\end{equation}

Now we know that $\ddot{\mathcal{D}} = - \dot{R}$, and
\[{V \over 2}\ddot{\mathcal{D}} = \int_X |\na e^{f_\vp}|^2d\mu - \int_X (e^{f_\vp} - 1 + \dot{\beta})^2 d\mu \geq \ve ||h_\perp||^2_{L^2(X,d\mu)} \geq C\ve R(\vp).\]

Thus, we have shown that the following differential inequality holds for the Ricci-Calabi-energy: 
\[\dot{R}(\vp) \leq -C\ve R(\vp),\]
and this means, that for some constant $C_0>0$ we have
\[R(\vp) \leq C_0e^{-C\ve t}\]
along the flow. Then we may establish an $L^1$-convergence of the potentials $\vp(t)$ along the inverse Monge-Ampere flow:
\[\int_X|\vp(t) - \vp(s)|\o_0^n \leq C \int_{s}^{t}\sqrt{R(\vp(\tau))}d\tau \xrightarrow[s,t \to +\infty]{}0.\]
This implies that $\vp(t)$ converges in $C^\infty$ exponentially fast. Also, the estimate for the Ricci-Calabi energy together with the argument, similar to one from \cite[Section 2]{PS04} imply that all the $L^2_k$-norms of $dd^c e^{f_\vp}$ decay exponentially fast. Since 
\[\dot{\o}_\vp = - dd^ce^{f_\vp}\]
along the inverse Monge-Ampere flow, we obtain the exponential convergence of metrics. Q.E.D. 

\hfill

\section{The Harnack-type inequality along the K\"ahler-Ricci flow and the inverse Monge-Ampere flow.}\label{SectionC0}

In this section we prove \ref{MainTheorem1}. First, we need the following lemma.

\hfill

\begin{lemma}\label{EnegryBound}
	Let $\vp(t)$ be a solution to either \ref{pMAKRF} or \ref{iMA}. Then
	\[-{1 \over V}\int_X \vp(t)\o^n_{\vp(t)} \leq n \sup_X \vp(t) + C.\]
\end{lemma}

\hfill

\begin{proof}
	For the inverse Monge-Ampere flow the statement follows from \cite{CHT17} and \cite{NK2024}. For the K\"ahler-Ricci flow the statement follows from \cite[(15)]{RubinsteinNadel}. However, we may give an independent proof for the KRF, as Rubinstein used the Perelman's estimates in his proof. Indeed,	
	\[-{1 \over V}\int_X \vp \o_\vp^n = (I-J)(\vp) - E(\vp) \leq nJ(\vp) -E(\vp) \leq {n \over V}\int_X \vp \o_0^n -(n+1)E(\vp).\]
	
	By the Jensen inequality, $\dot{E} \geq 0$, hence we obtained the desired bound. 
\end{proof}

\hfill

We also need the following statement:

\hfill

\begin{proposition}\label{LelongNumbers}
	 For any $p>1$ there is $C_p>0$, such that $\log||e^{-\vp}||_{L^p(X, \o_0)} \leq C_p(\sup_X \vp(t) + 1)$.
\end{proposition}

\hfill

\begin{proof}
	This follows from the Moser-Trudinger inequality \cite[Theorem 7]{GPT21}, applied to $u(t) = \vp(t) - \sup_X\vp(t) - 1$. This theorem, together with Young's inequality, guarantees, that for any $p>0$ there exists $C_p>0$ such that
	\[\int_X e^{-pu(t)}\o_0^n \leq C_p\exp\Bigg(-{C_p \over V}\int_X u(t) \o_\vp^n\Bigg).\] 
	The statement now follows from \ref{EnegryBound}. 
\end{proof}

\hfill

The next proposition establishes the most important part of \ref{MainTheorem1}.

\hfill

\begin{proposition}\label{infbound}
	Assume $\vp(t)$ solves either \ref{pMAKRF} or \ref{iMA} on a Fano manifold $(X,\o_0)$.  Then for any $\ve>0$ there is a constant $C_\ve>0$, which depends only on the initial data and $\ve$, such that 
	\[e^{-\ve \inf_{X\times [0;T]} \vp(t)} \leq C_\ve \sup_{t \in [0;T]}\int_X e^{-(2+\ve)\vp(t)}\o_0^n. \]
\end{proposition}

\hfill

\begin{proof}
	We adapt the argument of Phong and To from \cite[Lemma 1]{PT21}.
	
	Fix any $T>0$. Let 
	\[L = \inf_{X \times [0;T]}\vp = \vp(x_0,t_0).\] 
	Note that $t_0$ may be equal to $T$. Without loss of generality we may assume that $t_0>1$.
	
	Consider a ball $B_{1}(x_0)$ for $r$ small enough. Without loss of generality we may assume that we have coordinates in this ball, such that $x_0 = 0$. Let 
	\[w = \vp + {\d^2 \over 4}|z|^2 + (t-t_0)^2 .\]
	Clearly $w$ achieves its minimum at $(x_0,t_0)$.  
	
	Consider the set $\mathcal{U} = B_{1}(x_0) \times[t_0-{\delta \over 2}; t_0 ]$. Then $w \geq L + {\d^2 \over 4}$ on the parabolic boundary of $\mathcal{U}$.

	The lower contact set of $w$ is the following subset of $\mathcal{U}$:
	\[\Gamma = \left\{
	(x,t) \in \mathcal{U} ~\vline \quad
		\begin{aligned} 
			&w(x,t) \leq w(x_0,t_0) + {\delta^2 \over 4}, ~|D_x w|\leq {\d^2 \over 8},
			\\
			&w(y,s) \geq w(x,t) + D_x w(x,t)\cdot(y-x) ~\forall y \in \mathcal{U} ~\text{and}~ s \leq t
		\end{aligned}
		\right\}.\]
	By \cite{Krylov76, Tso85}, and \cite[pp. 5-6]{PT21}, there is $C_n>0$, which depends only on $n$, such that
	\[C_n\delta^{4n+2} \leq \int_\Gamma(-\dot{w})(\det w_{j \bar k})^2 dxdt.\]
	
	Clearly, we can choose $\d$ (depending only on $\o_0$) small enough, such that 
	\[ dd^c w \leq \o_\vp \quad \text{on} ~B_1(x_0).\] 
	Hence,
	\[(\det w_{j \bar k})^2 \leq e^{-2f_\vp - 2\vp + 2f_0 + 2\beta(t)}\det \hat{g}^2 \quad \text{on} ~\Gamma.\]
	
	Also, we have the following inequality:
	\[0 \leq -\dot{w} \leq - \dot{\vp} + \d \quad \text{on} ~\Gamma.\]
	
	Finally, we recall that $\beta(t) \leq \beta(0)$ along both flows, and 
	\[0\leq L - \vp + \d^2 \quad \text{on}~ \Gamma.\]
	Hence we obtain the following version of the ABP estimate
	\begin{equation}\label{FanoABP}
		C_n\delta^{4n+2} \leq Ce^{\ve L + \ve \d^2} \int_{\Gamma}(- \dot{\vp} +\d)e^{-2f_\vp - (2+ \ve)\vp}dxdt.
	\end{equation}
	Now we need  to estimate the integral on the right hand side for either the K\"ahler-Ricci flow \ref{pMAKRF} or the inverse Monge-Ampere flow \ref{iMA}.
	
	\hfill
	
	\textbf{The case of the K\"ahler-Ricci flow:}
	Recall that
	\[\dot{\vp} = -f_\vp.\]
	Thus, we clearly have
	\begin{align*}
		&\delta^{4n+2} \leq  C_{\d,\ve} e^{\ve L} \int_{\Gamma} (f_\vp + \d)e^{-2f_\vp} e^{-(2+\ve)\vp} dxdt
		\leq C_{\delta,\ve} e^{\ve L } \sup_{t \in [t_0 - \d/2,t_0 ]}\int_X e^{-(2+\ve)\vp}\o_0^n.
	\end{align*}
	Hence, we got the following inequality
	\[e^{-\ve L} \leq C_{\ve}\sup_{t \in [t_0 - \d/2,t_0 ]}\int_X e^{-(2+\ve)\vp(t)}\o_0^n,\]
	because our choice of $\d>0$ depends on $\o_0$.
	
	\hfill
	
	\textbf{The case of inverse Monge-Ampere flow:}
	
	In this case the same argument as before shows that 
	\[(-\dot{w})(\det(w_{j \bar k}))^2 \leq C{e^{f_\vp} - 1 + \d \over e^{2f_\vp}} e^{-2\vp} \leq C_\d e^{-2\vp}.\]
	Hence, we again obtain the inequality
	\[e^{-\ve L}\leq C_{\ve} \sup_{t \in [t_0 - \d/2,t_0 ]}\int_Xe^{-(2+\ve)\vp(t)}\o_0^n.\]
\end{proof}

\hfill

Now we can prove \ref{MainTheorem1}

\hfill

\textbf{Proof of \ref{MainTheorem1}:}

The proof is just a combination of \ref{LelongNumbers} and \ref{infbound}. Q.E.D.

\hfill

\begin{remark}
	
	It is clear, that \ref{MainTheorem1} is weaker than the pointwise Harnack estimate from \cite{RubinsteinNadel}. It would be nice to obtain this estimate for both flows. Here we discuss the case of the inverse Monge-Ampere flow.
	
	\begin{itemize}
		\item We would like to show that along the inverse Monge-Ampere flow the infimum of $\vp(t)$ always controls the supremum. First of all, the mean value inequality together with some properties of functionals along the flow imply the following:
		\[\sup_X \vp(t) \leq {1 \over V}\int_X \vp(t)\o_0^n + C_0 = J(\vp(t)) + C_0 \leq n(I-J)(\vp(t)) + C_0.\]
		
		However, recall that along the inverse Monge-Ampere flow we have 
		\[J(\vp) = {1 \over V}\int_X\vp \o_0^n,\]
		so we have
		\[(I-J)(\vp) = -{1 \over V}\int_X \vp\o_\vp^n \leq - \inf_X \vp.\]
		 Hence, we have the following Harnack inequality along the inverse Monge-Ampere flow:
		\[\sup_X \vp(t) \leq -n\inf_X \vp(t) + C_0.\]
		
		\item Assume that our manifold $X$ is K-unstable, and $\eta =0$. Then, by a theorem of Chi Li  \cite{ChiLi17}, Ding functional is unbounded. Moreover, Hisamoto showed in \cite{Hisamoto23}, that in this case 
		\[-\lim_{t \to +\infty} {\mathcal{D}(\vp(t)) \over t} >0.\]
		The author showed in \cite[Theorem 1.3]{NK2024}, that $-\inf_X \vp(t) \leq C(t+1)$ along the iMA flow (\ref{MainTheorem1} again establishes this result). Thus, for $t>1$ there are constants $A,B>0$, such that
		\[-A(t+1) \leq \mathcal{D}(\vp(t)) \leq -B(t+1).\] 
		So, we readily see, that in this case, there is $c>0$ such that
		\[-\inf_X \vp(t) \leq -c\mathcal{D}(\vp(t)).\] 
		On the other hand, we know that along the inverse Monge-Ampere flow we have
		\[\mathcal{D}(\vp(t)) = \beta(t) = -\log \Bigg({1 \over V}\int_X e^{f_0 -\vp}\o_0^n\Bigg).\]
		Hence, we can find $p>0$, such that:
		\[e^{-\inf_X \vp(t)} \leq e^{-p\mathcal{D}(\vp)} \leq {1 \over V}\int_X e^{f_0 - p\vp(t)}\o_0^n\]
		along the flow. Now, by \ref{LelongNumbers}, we can find a uniform constant $C>0$, such that:
		\[-\inf_X \vp(t) \leq C(\sup_X \vp(t) + 1).\]
		
		Thus, for the inverse Monge-Ampere flow on unstable Fano manifolds, we have the uniform Harnack inequality. 
	\end{itemize}
\end{remark}

\section{The proof of \ref{MainTheorem2}.}\label{SectionFinale}
Now we can prove \ref{MainTheorem2}. By \ref{TheMainTheorem} and \ref{MainTheorem1}, we only need to establish the uniform upper bound for $\sup_X \vp(t)$ along the flows.

\hfill 

\textbf{Proof of Part A:} 

By the main result of \cite{CDL26}, the existence of a K\"ahler--Einstein metric is equivalent to $L^1(X,\o_0^n)$-convergence of the inverse Monge-Ampere flow. While they proved this in the case when $\eta = 0$, it is clear, that this proof works for $\eta \geq 0$ too, as the proof uses only the convexity of $\mathcal{D}$ and the properties of geodesics in the space of K\"ahler metrics. On the other hand, the $L^1(X,\o_0^n)$-convergence implies that $\int_X \vp(t)\o_0^n$ is uniformly bounded from above. Then the upper bound for $\sup_X\vp(t)$ follows from the mean value property of the PSH functions.

\hfill

\textbf{Proof of Part B:}

First of all, our assumptions on $\Aut_0(X,\eta)$ guarantee, that existence of a twisted K\"ahler--Einstein metric implies the existence of the unique $K$-invariant twisted K\"ahler--Einstein metric.

Let $\vp(t)$ be a unique solution to the K\"ahler-Ricci flow \ref{pMAKRF}. Note that if $\o_0$ is $K$-invariant, then $\vp(t) \in \mathcal{H}^K$. From \ref{pMAKRF} we have
\begin{equation}\label{varphi}
	{1 \over V}\int_X\vp\o^n_\vp = {1 \over V}\int_X\dot{\vp}\o^n_\vp - {1 \over V}\int_X\log \frac{\o^n_\vp}{\o^n_0}\o^n_\vp + {1 \over V}\int_Xf_0\o^n_\vp + \beta(t).
\end{equation}

The existence of twisted K\"ahler--Einstein metric and our assumptions on $\Aut_0(X,\eta)$ imply that there is a unique $K$-invariant K\"ahler--Einstein metric. This implies that both Mabuchi and Ding functionals are coercive by \ref{PSSWDR}, so the Moser-Trudinger inequality holds. So, along the flow we have the following inequality:

	\[\mathcal{M}(\vp(t)) \geq AJ(\vp(t)) -B.\]
	In particular, both $\mathcal{M}(\vp)$ and $J(\vp)$ (hence $I(\vp)$) are bounded along the flow. Next, \ref{MabuchiAndDing} implies that
	\[{1\over V}\int_X \dot{\vp}\o^n_\vp = \mathcal{M}(\vp) - \mathcal{D}(\vp),\]
	hence the integral on the left hand side is bounded.
		
	Finally, by \ref{ConvexityOfBeta} we know that $\beta(t)$ is bounded from above. From equation \ref{varphi} we see, that
	\[\int_X \vp \o^n_\vp \leq C.\]
	
	Hence, from the upper bound on $I(\vp)$ we deduce the following inequality
	\[{1 \over V}\int_X \vp \o^n_0 \leq C,\]
	and, by the mean-value inequality for PSH functions, we obtain the uniform upper bound for $\sup_X \vp(t)$ along the K\"ahler-Ricci flow.
 Q.E.D.

\hfill

%%%%%%%%%%%%%%%%%%%%%%%%%%%%%%%%%%%
%%%%%%%%%%%%%%%%%%%%%%%%%%%%%%%%%%%
%%%%%%%%%%%%%%%%%%%%%%%%%%%%%%%%%%%

%%%%%%%%%%%%%%%%%%%%%%%%%%%%%%%%%%%

\hfill

\hfill

\hfill

\noindent Beijing Institute of Mathematical Sciences and Applications, China

\noindent nklemyatin@bimsa.cn

%\noindent Department of Mathematics, Columbia University, New York, NY 10027 USA

%\noindent nk2957@columbia.edu
%
%\noindent nklemyatin@math.columbia.edu


\begin{thebibliography}{XX}
	{\small
		\bibitem{Aubin84}
		T.~Aubin,
		\emph{R\'eduction du cas positif de l'\'equation de Monge--Amp\`ere
			sur les vari\'et\'es K\"ahl\'eriennes compactes \`a la d\'emonstration
			d'une in\'egalit\'e},
		J. Funct. Anal. \textbf{57} (1984), no.~2, 143--153.
		\href{https://doi.org/10.1016/0022-1236(84)90093-4}{doi:10.1016/0022-1236(84)90093-4}.
		
		\bibitem{Berman16}
		R.J. Berman.
		{\em K-polystability of $\mathbb{Q}$-Fano varieties admitting
			K\"ahler--Einstein metrics},
		Invent. Math. 203 (2016), no. 3, 973--1025.
		\href{https://doi.org/10.1007/s00222-015-0607-7}
		{doi:10.1007/s00222-015-0607-7}.
		
		\bibitem{BBGZ13}
		R.J. Berman, S. Boucksom, V. Guedj, A. Zeriahi.
		{\em A variational approach to complex Monge-Amp\`ere equations},
		Publ. Math. Inst. Hautes \'Etudes Sci. 117 (2013), 179--245.
		\href{https://doi.org/10.1007/s10240-012-0046-6}
		{doi:10.1007/s10240-012-0046-6}.
					
		\bibitem{BBEGZ19}
		R.J. Berman, S. Boucksom, P. Eyssidieux, V. Guedj, A. Zeriahi.
		{\em K\"ahler--Einstein metrics and the K\"ahler-Ricci flow
			on log Fano varieties},
		J. Reine Angew. Math. 751 (2019), 27--89.
		\href{https://doi.org/10.1515/crelle-2016-0033}
		{doi:10.1515/crelle-2016-0033}.
		
		\bibitem{BBJ21}
		R.~J. Berman, S. Boucksom, and M. Jonsson.
		{\em A variational approach to the Yau--Tian--Donaldson conjecture},
		J. Amer. Math. Soc. {\bf 34} (2021), no.~3, 605--652.
		
		\bibitem{BDL20}
		R.~J.~Berman, T.~Darvas, and C.~H.~Lu,
		\emph{Regularity of weak minimizers of the $K$-energy and applications
			to properness and $K$-stability},
		Ann. Sci. \'Ec. Norm. Sup\'er. (4) \textbf{53} (2020), no.~2, 267--289.
		\href{https://doi.org/10.24033/asens.2422}{doi:10.24033/asens.2422}.
		
		\bibitem{Bern09}
		B. Berndtsson.
		{\em A Brunn--Minkowski type inequality for Fano manifolds and some
			uniqueness theorems in K\"ahler geometry},
		Invent. Math. {\bf 200} (2015), no.~1, 149--200.
		
		\bibitem{Cao85}
		H.-D.~Cao,
		\emph{Deformation of K\"ahler metrics to K\"ahler--Einstein metrics
			on compact K\"ahler manifolds},
		Invent. Math. \textbf{81} (1985), no.~2, 359--372.
		\href{https://doi.org/10.1007/BF01389058}{doi:10.1007/BF01389058}.
		
		\bibitem{ChenCheng21II}
		X.~Chen and J.~Cheng,
		\emph{On the constant scalar curvature K\"ahler metrics (II)---Existence results},
		J. Amer. Math. Soc. \textbf{34} (2021), no.~4, 937--1009.
		\href{https://doi.org/10.1090/jams/966}{doi:10.1090/jams/966}.
		
		\bibitem{CDS15a}
		X. Chen, S. Donaldson, S. Sun.
		{\em K\"ahler--Einstein metrics on Fano manifolds. I: Approximation of metrics
			with cone singularities},
		J. Amer. Math. Soc. 28 (2015), no. 1, 183--197.
		\href{https://doi.org/10.1090/S0894-0347-2014-00799-2}
		{doi:10.1090/S0894-0347-2014-00799-2}.
		
		\bibitem{CDS15b}
		X. Chen, S. Donaldson, S. Sun.
		{\em K\"ahler--Einstein metrics on Fano manifolds. II: Limits with cone angle
			less than $2\pi$},
		J. Amer. Math. Soc. 28 (2015), no. 1, 199--234.
		\href{https://doi.org/10.1090/S0894-0347-2014-00800-6}
		{doi:10.1090/S0894-0347-2014-00800-6}.
		
		\bibitem{CDS15c}
		X. Chen, S. Donaldson, S. Sun.
		{\em K\"ahler--Einstein metrics on Fano manifolds. III: Limits as cone angle
			approaches $2\pi$ and completion of the main proof},
		J. Amer. Math. Soc. 28 (2015), no. 1, 235--278.
		\href{https://doi.org/10.1090/S0894-0347-2014-00801-8}
		{doi:10.1090/S0894-0347-2014-00801-8}.
		
		\bibitem{ChenWang10}
		X.~Chen and B.~Wang,
		\emph{Remarks on K\"ahler Ricci Flow},
		\href{https://doi.org/10.1007/s12220-009-9113-8}
		{J. Geom. Anal. \textbf{20} (2010), no.~2, 335--353}.
				
		\bibitem{B09a}
		Z.Blocki.
		{\em A gradient estimate in the Calabi-Yau theorem},
		Math. Ann. 344 (2009), no.
		2, 317-327.
		
		\bibitem{BEG13}
		S. Boucksom, P. Eyssidieux, V. Guedj (eds.).
		{\em An Introduction to the K\"ahler-Ricci Flow},
		Lecture Notes in Mathematics 2086,
		Springer, Cham, 2013.
		\href{https://doi.org/10.1007/978-3-319-00819-6}
		{doi:10.1007/978-3-319-00819-6}.
		
		\bibitem{CHT17}
		T.Collins, T.Hisamoto, R.Takahashi.
		{\em The inverse Monge-Ampere flow and applications to K\"ahler--Einstein metrics},J. Differential Geom. 120 (2022), no. 1, 51--95. 
		
		
		\bibitem{CS16}
		T.C. Collins, G. Sz\'ekelyhidi.
		{\em The twisted K\"ahler-Ricci flow},
		J. Reine Angew. Math. 716 (2016), 179--205.
		
		\bibitem{CDL26}
		J.~Chu, T.~Darvas, and Y.~Liu,
		\emph{The inverse Monge--Amp\`ere flow on klt Fano varieties},
		\href{https://arxiv.org/abs/2610.36414}{arXiv:2610.36414} (2026).
		
		\bibitem{Darvas15}
		T.~Darvas,
		\emph{The Mabuchi geometry of finite energy classes},
		\href{https://doi.org/10.1016/j.aim.2015.08.005}
		{Adv. Math. \textbf{285} (2015), 182--219}.
		
		\bibitem{DarvasHe17}
		T.~Darvas and W.~He,
		\emph{Geodesic rays and K\"ahler--Ricci trajectories on Fano manifolds},
		\href{https://doi.org/10.1090/tran/6878}
		{Trans. Amer. Math. Soc. \textbf{369} (2017), no.~7, 5069--5085}.
		
		\bibitem{DR17}
		T. Darvas, Y.A. Rubinstein.
		{\em Tian's properness conjectures and Finsler geometry
			of the space of K\"ahler metrics},
		J. Amer. Math. Soc. 30 (2017), no. 2, 347--387.
		\href{https://doi.org/10.1090/jams/873}
		{doi:10.1090/jams/873}.
		
		\bibitem{DatarSzekelyhidi16}
		V.~Datar and G.~Sz\'ekelyhidi,
		\emph{K\"ahler--Einstein metrics along the smooth continuity method},
		Geom. Funct. Anal. \textbf{26} (2016), no.~4, 975--1010.
		\href{https://doi.org/10.1007/s00039-016-0377-4}{doi:10.1007/s00039-016-0377-4}.
		
		\bibitem{Futaki83}
		A.~Futaki,
		\emph{An obstruction to the existence of Einstein K\"ahler metrics},
		Invent. Math. \textbf{73} (1983), no.~3, 437--443.
		\href{https://doi.org/10.1007/BF01388438}{doi:10.1007/BF01388438}.
		
		\bibitem{FM95}
		A. Futaki and T. Mabuchi.
		{\em Bilinear forms and extremal K\"ahler vector fields associated with
			K\"ahler classes.}
		Math. Ann. \textbf{301} (1995), no.~2, 199--210.
		
		\bibitem{GZ17}
		V. Guedj, A. Zeriahi.
		{\em Degenerate Complex Monge-Amp\`ere Equations},
		EMS Tracts in Mathematics 26,
		European Mathematical Society, Z\"urich, 2017.
		\href{https://doi.org/10.4171/167}{doi:10.4171/167}.
		
		\bibitem{GPS22}
		B. Guo, D.H. Phong, J. Sturm.
		{\em On the K\"ahler-Ricci flow on Fano manifolds},
		Pure Appl. Math. Q. 18 (2022), no. 2, 573--581.
		\href{https://doi.org/10.4310/PAMQ.2022.v18.n2.a9}
		{doi:10.4310/PAMQ.2022.v18.n2.a9}.
				
		\bibitem{GPT21}
		B. Guo, D.H. Phong, F. Tong.
		{\em On $L^\infty$ estimates for complex Monge-Amp\`ere equations},
		Ann. of Math. (2) 198 (2023), no. 1, 393--418.
		\href{https://arxiv.org/abs/2106.02224}{arXiv:2106.02224}.
		
		\bibitem{He}
		W.~He,
		\emph{On the convergence of the Calabi flow},
		\href{https://doi.org/10.1090/S0002-9939-2014-12318-5}
		{Proc. Amer. Math. Soc. \textbf{143} (2015), no.~3, 1273--1281}.
		
		\bibitem{Hisamoto23}
		T.~Hisamoto,
		\emph{Geometric flow, multiplier ideal sheaves and optimal destabilizer
			for a Fano manifold},
		\href{https://doi.org/10.1007/s12220-023-01253-6}{J. Geom. Anal. 33 (2023), no.~8, Paper No.~265}.
		
		
		\bibitem{JS24}
		W. Jian, Y. Shi.
		{\em $L^\infty$ estimates for K\"ahler-Ricci flow on K\"ahler--Einstein
			Fano manifolds: A new derivation},
		Proc. Amer. Math. Soc. 152 (2024), no. 3, 1279--1286.
		\href{https://doi.org/10.1090/proc/16597}
		{doi:10.1090/proc/16597}.
		
		
		\bibitem{JST23}
		W. Jian, J. Song, G. Tian.
		{\em A new proof of Perelman's scalar curvature and diameter estimates
			for the K\"ahler-Ricci flow on Fano manifolds},
		Math. Ann. 395 (2026), Paper No. 63.
		\href{https://doi.org/10.1007/s00208-026-03487-5}
		{doi:10.1007/s00208-026-03487-5}.
		
		\bibitem{NK2024}
		N.Klemyatin,
		{\em Convergence of the inverse Monge-Ampere flow and Nadel multiplier ideal sheaves},
		arXiv:2411.17978 
		
		\bibitem{Kolodziej98}
		S.~Ko{\l}odziej,
		\emph{The complex Monge--Amp\`ere equation},
		Acta Math. \textbf{180} (1998), no.~1, 69--117.
		\href{https://doi.org/10.1007/BF02392879}{doi:10.1007/BF02392879}.
		
		\bibitem{Krylov76}
		N.~V.~Krylov,
		\emph{Sequences of convex functions and estimates of the maximum
			of the solution of a parabolic equation},
		\href{https://doi.org/10.1007/BF00967569}
		{Siberian Math. J. \textbf{17} (1976), no.~2, 226--236}.
		
		\bibitem{ChiLi17}
		C.~Li,
		\emph{Yau--Tian--Donaldson correspondence for K-semistable Fano manifolds},
		\href{https://doi.org/10.1515/crelle-2014-0156}{J. Reine Angew. Math. 733 (2017), 55--85}.
		
		\bibitem{YangLi21}
		Y.Li,
		{\em On collapsing Calabi-Yau fibrations}, 
		J. Differential Geom. 117
		(2021), no. 3, 451–483.
		
		\bibitem{Mab01}
		T. Mabuchi.
		{\em K\"ahler--Einstein metrics for manifolds with nonvanishing Futaki character.} 
		Tohoku Math. J. (2) 53 (2001), no. 2, 171–182
		
		\bibitem{Matsushima57}
		Y.~Matsushima,
		\emph{Sur la structure du groupe d'hom\'eomorphismes analytiques
			d'une certaine vari\'et\'e kaehl\'erinne},
		Nagoya Math. J. \textbf{11} (1957), 145--150.
		\href{https://doi.org/10.1017/S0027763000002026}
		{doi:10.1017/S0027763000002026}.
		
		\bibitem{SesumTian}
		N. \v{S}e\v{s}um, G. Tian.
		{\em Bounding scalar curvature and diameter along the
			K\"ahler Ricci flow (after Perelman)},
		J. Inst. Math. Jussieu 7 (2008), no. 3, 575--587.
		\href{https://doi.org/10.1017/S1474748008000133}
		{doi:10.1017/S1474748008000133}.
		
		\bibitem{PSS07}
		D.H. Phong, N. \v{S}e\v{s}um, J. Sturm.
		{\em Multiplier ideal sheaves and the K\"ahler-Ricci flow},
		Comm. Anal. Geom. 15 (2007), no. 3, 613--632.
		\href{https://doi.org/10.4310/CAG.2007.v15.n3.a7}
		{doi:10.4310/CAG.2007.v15.n3.a7}.
		
		\bibitem{PSS-MA-Survey}
		D.H. Phong, J.Song, J.Sturm.
		{\em Complex Monge-Ampère equations},
		Surveys in Differential Geometry, Volume 17 (2012) Number 1, 327-410
		
		\bibitem{PSSW08}
		D.H. Phong, J. Song, J. Sturm, B. Weinkove.
		{\em The Moser-Trudinger inequality on
			K\"ahler--Einstein manifolds},
		Amer. J. Math. 130 (2008), no. 4, 1067--1085.
		\href{https://doi.org/10.1353/ajm.0.0013}
		{doi:10.1353/ajm.0.0013}.
		
				
		\bibitem{PSSW09}
		D.~H.~Phong, J.~Song, J.~Sturm, and B.~Weinkove,
		\emph{The K\"ahler--Ricci flow and the $\bar{\partial}$ operator on vector fields},
		\href{https://doi.org/10.4310/jdg/1236604346}
		{J. Differential Geom. \textbf{81} (2009), no.~3, 631--647}.
		
		\bibitem{PS04}
		D. H. Phong and J. Sturm,
		{\em On stability and the convergence of the K\"ahler-Ricci flow},
		J. Differential Geom. {\bf 72} (2006), no. 1, 149--168.
		\href{https://arxiv.org/abs/math/0412185}{arXiv:math/0412185}.
		
		\bibitem{PS09c}
		D.~H.~Phong and J.~Sturm,
		\emph{On pointwise gradient estimates for the complex
			Monge--Amp\`ere equation},
		in \emph{Advances in Geometric Analysis}, Adv. Lect. Math. (ALM),
		vol.~21, International Press, Somerville, MA, 2012, pp.~87--95.
		
		\bibitem{PT21}
		D.H. Phong, D.T. T\^{o}.
		{\em Fully non-linear parabolic equations on compact Hermitian manifolds},
		Ann. Sci. \'{E}c. Norm. Sup\'er. (4) 54 (2021),
		no. 3, 793--829.
		
		\bibitem{RS21}
		J. Ross and G. Sz\'ekelyhidi.
		{\em Twisted K\"ahler--Einstein metrics.}
		Pure Appl. Math. Q. \textbf{17} (2021), no.~3, 1025--1044.
		
		\bibitem{RubinsteinNadel}
		Y.Rubinstein,
		{\em On the construction of Nadel multiplier ideal sheaves and the limiting behavior of the Ricci flow,}
		Trans. Amer. Math. Soc. 361 (2009), 5839-5850.
		
		\bibitem{Sto09}
		J. Stoppa.
		{\em Twisted constant scalar curvature K\"ahler metrics and K\"ahler slope stability.}
		J. Differential Geom. \textbf{83} (2009), no.~3, 663--691.
		
		\bibitem{Tian15}
		G. Tian.
		{\em K-stability and K\"ahler--Einstein metrics},
		Comm. Pure Appl. Math. 68 (2015), no. 7, 1085--1156;
		corrigendum, ibid. 68 (2015), no. 11, 2082--2083.
		\href{https://doi.org/10.1002/cpa.21578}{doi:10.1002/cpa.21578};
		\href{https://doi.org/10.1002/cpa.21612}{doi:10.1002/cpa.21612}.
		
		\bibitem{TZ07}
		G. Tian, X. Zhu.
		{\em Convergence of K\"ahler-Ricci flow},
		J. Amer. Math. Soc. 20 (2007), no. 3, 675--699.
		\href{https://doi.org/10.1090/S0894-0347-06-00552-2}
		{doi:10.1090/S0894-0347-06-00552-2}.
		
		\bibitem{TZ13}
		G. Tian, X. Zhu.
		{\em Convergence of the K\"ahler-Ricci flow on Fano manifolds},
		J. Reine Angew. Math. 678 (2013), 223--245.
		\href{https://doi.org/10.1515/crelle.2012.021}
		{doi:10.1515/crelle.2012.021}.
		
		\bibitem{Tso85}
		K. Tso.
		{\em On an Aleksandrov-Bakel'man type maximum principle
			for second-order parabolic equations},
		Comm. Partial Differential Equations 10 (1985),
		no. 5, 543--553.
		
		\bibitem{Yao22}
		Y.~Yao,
		\emph{Mabuchi solitons and relative Ding stability of toric Fano varieties},
		Int. Math. Res. Not. IMRN (2022), no.~24, 19790--19853.
		\href{https://doi.org/10.1093/imrn/rnab226}{doi:10.1093/imrn/rnab226}.
		
		\bibitem{Yao26}
		Y.~Yao, \emph{Smooth convergence of the inverse Monge--Amp\`ere flow on Fano manifolds},
		arXiv:2612.03687 [math.DG] (2026).
		
		\bibitem{Yau78}
		S.-T.~Yau,
		\emph{On the Ricci curvature of a compact K\"ahler manifold
			and the complex Monge--Amp\`ere equation, I},
		Comm. Pure Appl. Math. \textbf{31} (1978), no.~3, 339--411.
		\href{https://doi.org/10.1002/cpa.3160310304}{doi:10.1002/cpa.3160310304}.
		
 

}
\end{thebibliography}
\end{document}